\documentclass{amsart}

\usepackage{color}

\usepackage{amsmath,amssymb,amsthm}
\usepackage{hyperref}

\usepackage{tikz}

\theoremstyle{plain}
\newtheorem{theorem}{Theorem}[section]
\newtheorem{lemma}[theorem]{Lemma}

\newtheorem{corollary}[theorem]{Corollary}
\newtheorem{proposition}[theorem]{Proposition}

\theoremstyle{definition}

\theoremstyle{remark}

\newcommand{\Ind}{\operatorname{Ind}}

\newcommand{\tr}{\operatorname{tr}}
\newcommand{\Down}{\operatorname{Down}}
\newcommand{\Grid}{\operatorname{Grid}}
\newcommand{\Good}{\operatorname{Good}}
\newcommand{\Row}{\operatorname{Row}}
\newcommand{\Col}{\operatorname{Col}}
\newcommand{\Rect}{\operatorname{Rect}}
\newcommand{\Ht}{\operatorname{Ht}}
\newcommand{\Part}{\operatorname{Part}}
\newcommand{\Dist}{\operatorname{Dist}}
\newcommand{\Eq}{\operatorname{Eq}}
\newcommand{\Num}{\operatorname{Num}}
\newcommand{\Add}{\operatorname{Add}}
\newcommand{\Mult}{\operatorname{Mult}}
\newcommand{\Adj}{\operatorname{Adj}}

\begin{document}

\hyphenpenalty=10000
\exhyphenpenalty=10000
\emergencystretch=2em

\title[Picture coverability]{Combinatorial and computational properties of picture coverability}

\author[N. Bazhenov]{Nikolay Bazhenov}
\address[N. Bazhenov]{Nanyang Technological University, 21 Nanyang Link, 637371, Singapore}
\email{nikolay.bazhenov@ntu.edu.sg}

\author[M. Mustafa]{Manat Mustafa}
\address[M. Mustafa]{School of Computing and Artificial Intelligence (SCAI), Nazarbayev University, 53 Qabanbaybatyr Avenue, Astana, 010000, Kazakhstan}
\email{manat.mustafa@nu.edu.kz}

\author[N. Yerimbet]{Nuraly Yerimbet}
\address[N. Yerimbet]{School of Computing and Artificial Intelligence (SCAI), Nazarbayev University, 53 Qabanbaybatyr Avenue, Astana, 010000, Kazakhstan}
\email{nuraly.yerimbet@nu.edu.kz}

\date{\today}

\keywords{Picture coverability, combinatorics on words, slim lattices, down-sets, Young's lattice, quasiperiodicity, undecidability.}

\begin{abstract}
A rectangular pattern covers a picture if every cell belongs to an
occurrence of the pattern. We study the partial order on finite pictures
given by this relation. The covers of any finite picture form a slim
lattice in which meets are computed by taking the minimum in each
dimension. The pentagon $N_5$ occurs as such a lattice, whereas a certain
seven-element slim lattice cannot occur even as a sublattice.

For every $N,M\geq 1$ we construct a binary picture $G$ whose covers form
the product of chains of sizes $N$ and $M$. Every down-set of this product
is the set of common covers of $G$ and a second binary picture.
In particular, $\binom{N+M}{N}$ is the maximum number of distinct
sets of common covers when the fixed picture has covers of $N$
distinct heights and $M$ distinct widths. We use the realization
theorem to prove that the first-order theory of the covering order
is undecidable.

For infinite binary words and pictures we take primitive recursive
programs as input. We prove that the index sets for coverability
and multi-scale coverability are
$\Sigma^0_2$-complete and $\Pi^0_3$-complete, respectively.
\end{abstract}

\maketitle

\section{Introduction}

A finite word $u$ \emph{covers} a word $w$ if every position of $w$
lies in an occurrence of $u$ contained in $w$. These occurrences may
overlap, as in the covering of $01010$ by $010$. The covers of a
finite word form a chain under the covering relation. If $u$ and $v$
both cover $w$ and $|u|\leq |v|$, then $u$ covers $v$
(see Lemma~\ref{lem:cover-words-easy}).

We call a rectangular array of letters a \emph{picture}. A picture $A$
covers a picture $T$, in symbols $A\preceq T$, if translates of $A$
occurring in $T$ cover all its cells. Already the constant $2\times 2$
picture has two incomparable covers, of dimensions $1\times 2$
and $2\times 1$. We study the order of the set $\mathord\downarrow T$
of all covers of $T$ and determine, for a family of binary pictures
$T$, which subsets of $\mathord\downarrow T$ occur as the common
covers of $T$ and a second picture.

\subsection*{Main results}
Let $\mathcal C^2_\Sigma$ denote the covering order on finite pictures
over a finite alphabet $\Sigma$ with at least two letters. We prove
that each principal ideal $\mathord\downarrow T$ of $\mathcal C^2_\Sigma$
is a finite \emph{slim} lattice, i.e., no three of its join-irreducible
elements are pairwise incomparable (Theorem~\ref{thm:slim}).
The dimensions of a cover determine its position in the order. In
particular, if $T$ has covers of dimensions $h\times w$ and
$h'\times w'$, then it has a cover of dimensions
\[
 \min(h,h')\times\min(w,w').
\]
This cover is their meet.
In Proposition~\ref{prop:two-examples} we construct a binary picture
whose covers form the pentagon $N_5$. The join of its $3\times5$
and $5\times3$ covers has dimensions $11\times27$. We also exhibit
a seven-element slim lattice which does not embed as a sublattice
into any principal ideal. The proof uses the following consequence
of Lemma~\ref{lem:extension}. If $T$ has
covers of dimensions $r\times w$ and $s\times w$, where $r<s$, then
every cover of dimensions $s\times v$ gives rise to one of
dimensions $r\times v$.

Fix a picture $G$. By transitivity, the set of common covers
\[
 \mathord\downarrow G\ \cap\ \mathord\downarrow T
\]
is a down-set of $\mathord\downarrow G$ for every picture $T$.
Write $C_N$ for the chain with $N$ elements. In
Theorem~\ref{thm:realization} we construct, for each $N,M\geq1$,
a binary picture $G_{N,M}$ such that
\[
 \mathord\downarrow G_{N,M}\cong C_N\times C_M
\]
and every down-set of this grid occurs as the set of common covers of
$G_{N,M}$ and some binary picture $T$. For a nonempty proper down-set
we construct one auxiliary picture for each minimal element of its
complement. This picture excludes the given element and all those
above it. We then stack the auxiliary pictures in such a way that
each excluded pattern still leaves a cell uncovered.

As a consequence, if the covers of $G$ have $N$ distinct heights and
$M$ distinct widths, the number of different sets of common covers
obtained by varying $T$ is at most $\binom{N+M}{N}$, and the bound is
attained for every $N,M$ (Corollary~\ref{cor:count}). Moreover, every
finite poset with no three-element chain occurs as an induced subposet
of the covering order on binary pictures (Corollary~\ref{cor:two-levels}).

The down-sets of $C_N\times C_M$ are the Young diagrams
that fit in an $N\times M$ rectangle. By comparing sets of common
covers, we can recover their inclusion order using only $\preceq$.
We show how to define addition and multiplication up to $\min(N,M)$
in these finite lattices of partitions. It follows that the first-order
theory of $\mathcal C^2_\Sigma$ is undecidable
(Theorem~\ref{thm:undec}), although one can test in linear time whether
one given finite picture covers another~\cite{Popa-19}.

For an infinite picture given by a program computing its entries, one
can instead ask whether the picture has a finite cover, or whether it
has covers of arbitrarily large height and width simultaneously.
Section~\ref{sect:index-sets} determines the exact complexity of these
questions for primitive recursive pictures and of their analogues for
right-infinite words. In both dimensions, testing a prescribed cover,
asking for some cover, and asking for covers at arbitrarily large
scales give three distinct levels of the arithmetical hierarchy.

\subsection*{Related work}
Quasiperiodicity was introduced in the string-algorithm literature
by Apostolico and Ehrenfeucht~\cite{AE-93}. For a word of length $n$,
one can find a shortest cover~\cite{AFI1991} and all cover
lengths~\cite{MooreSmyth1994,MooreSmyth1995} in $O(n)$ time.
Crochemore, Iliopoulos, and Korda~\cite{CrochemoreIliopoulosKorda1998}
gave a linear-time algorithm for finding all square covers of a square
matrix. For rectangular pictures, Popa and Tanasescu~\cite{Popa-19}
gave a linear-time test for a proposed cover. Over a polynomially
bounded integer alphabet, Charalampopoulos et al.~\cite{CharalampopoulosEtAl2021} found algorithms computing a
minimum-area rectangular cover in $O(n)$ time and all rectangular
covers in $\widetilde O(n^{4/3})$ time, where $n$ is the number of
cells. Their analysis uses the relation between covers and patterns
occurring at all four corners. We recall this relation in
Section~\ref{sect:prelim} and use it to study the order of all covers.

Marcus~\cite{Marcus2002,Marcus-04} initiated the study of
quasiperiodicity for right-infinite words. Lev\'e and
Richomme~\cite{LeveRichomme2004,LeveRichomme2007} studied the
relationship with factor complexity and characterized the
quasiperiodic Sturmian words. Glen, Lev\'e, and
Richomme~\cite{GlenLeveRichomme2008} treated episturmian words.
Monteil and Marcus~\cite{MM-06} introduced multi-scale
quasiperiodicity. Gamard and Richomme~\cite{Gamard-19} studied
coverability and multi-scale coverability for infinite pictures and
their connections with aperiodicity, recurrence, frequencies, and
entropy. For the Fibonacci word, Mousavi, Schaeffer, and
Shallit~\cite{MousaviSchaefferShallit2016} used automata to
characterize the lengths of the prefixes that cover it. Our results
on infinite words and pictures concern the uniform problem in which
a program for the word or picture is part of the input.

\section{Pictures, covers and borders}\label{sect:prelim}

Throughout, $\Sigma$ is a finite alphabet with at least two symbols,
two of which we denote by $0$ and $1$. We put $\omega=\{0,1,\ldots\}$
and $[m\dots n]=\{i\in\mathbb Z:m\leq i\leq n\}$.
A finite picture $T$ of height $h_T$ and width $w_T$ is a map
\[
 T\colon [0\dots h_T-1]\times[0\dots w_T-1]\longrightarrow\Sigma,
 \qquad h_T,w_T\geq1.
\]
We index the rows from top to bottom and the columns from left to
right. An \emph{occurrence} of $A$ in $T$ starting at $(p,q)$ is a
translate of the domain of $A$ contained in the domain of $T$ such that
\[
 T(p+i,q+j)=A(i,j)
 \quad\text{for all }0\leq i<h_A,\ 0\leq j<w_A.
\]
We allow translations only. We write $A\preceq T$ if every cell of
$T$ lies in such an occurrence, and $A\prec T$ if also $A\ne T$.

The relation $\preceq$ is reflexive and transitive, since one can
cover each occurrence of a picture by occurrences of any of its
covers. Mutual coverability implies equality of both dimensions
and hence equality of the pictures. We thus obtain the poset
$\mathcal C^2_\Sigma$ of finite pictures ordered by $\preceq$.
For $1\leq h\leq h_T$ and $1\leq w\leq w_T$, we denote the
upper-left $h\times w$ subpicture of $T$ by $T_{h,w}$.

We use the same terminology for finite words, viewed as pictures of
height one. A \emph{factor} of a word is a contiguous subword.
A \emph{border} of a word is a nonempty word occurring both as a
prefix and as a suffix. A border of a picture occurs at all four
corners. We allow a word or picture to be its own border. Every cover
is a border, since an occurrence containing a corner must be aligned
with both edges at that corner.

For the word case of the following lemma see~\cite{AFI1991}.
The picture case is used for candidate covers in
\cite[proof of Lemma~10(c)]{CharalampopoulosEtAl2021}.
We include the argument for arbitrary borders.

\begin{lemma}\label{lem:cover-words-easy}
\textnormal{(1)}\ If $u$ covers a word $x$, $v$ is a border of $x$
and $|u|\leq|v|$, then $u$ covers $v$.

\textnormal{(2)}\ If $A$ covers a picture $T$, $B$ is a border of
$T$, $h_A\leq h_B$ and $w_A\leq w_B$, then $A$ covers $B$.
\end{lemma}
\begin{proof}
\textbf{(1)}\ Put $k=|u|$ and $l=|v|$. For $0\leq i\leq l-k$,
an occurrence of $u$ in $x$ covering $i$ starts at or before $i$.
It therefore lies in the prefix $v$. Since $u$ and $v$ are both
suffixes of $x$, the word $u$ is a suffix of $v$. This occurrence
covers all remaining positions of $v$.

\smallskip
\textbf{(2)}\ Put $a=h_A$, $b=w_A$, $c=h_B$ and $d=w_B$.
Every occurrence of $A$ covering a cell on the bottom edge of $T$
ends at that edge. These occurrences cover the whole strip formed by
the last $a$ rows of $T$. Regarding columns as letters, we see that
the last $a$ rows of $B$ form a border of this strip, by the two
bottom-corner occurrences of $B$. By (1), $A$ covers the last $a$
rows of $B$. The same argument applied to the right edge shows that
$A$ covers the last $b$ columns of $B$.

It remains to cover a cell $(i,j)$ with $i<c-a$ and $j<d-b$.
Place $B$ at the upper-left corner of $T$ and choose an occurrence
of $A$ covering $(i,j)$. Its starting position $(p,q)$ satisfies
$0\leq p\leq i<c-a$ and $0\leq q\leq j<d-b$. Thus the occurrence is
contained in $B$.
\end{proof}

In particular, any two covers of a finite word are comparable.
For pictures, the same argument applies whenever the dimensions
are comparable in the product order.

\section{The lattice of covers of a finite picture}\label{sect:algebra}

A subset $I$ of a poset $P$ is a \emph{down-set} if $x\leq y$ and
$y\in I$ imply $x\in I$. An \emph{ideal} is a nonempty down-set
in which any two elements have a common upper bound belonging to
the down-set. In particular,
$\mathord\downarrow y=\{x\in P:x\leq y\}$ is the principal ideal
generated by $y$. Every finite ideal is principal, since it has a
greatest element.

An element $a$ of a lattice is \emph{join-irreducible} if $a=b\vee c$
implies $a=b$ or $a=c$. A finite lattice is \emph{slim} if no three
of its join-irreducible elements are pairwise incomparable
\cite{CzedliSchmidt2012}. Including the least element among the
join-irreducibles makes no difference to this condition.

\begin{theorem}\label{thm:slim}
For every finite picture $T$, the principal ideal $\mathord\downarrow T$
is a finite slim lattice. The map
\[
 A\longmapsto (h_A,w_A)
\]
is an order embedding of this lattice into
$[1\dots h_T]\times[1\dots w_T]$ which preserves meets.
\end{theorem}
\begin{proof}
Put $L=\mathord\downarrow T$. Since every cover is a border, a cover
of dimensions $h\times w$ must be $T_{h,w}$. In particular, $L$ is
finite. By Lemma~\ref{lem:cover-words-easy}(2), for all $A,B\in L$,
\begin{equation}\label{eq:s4-dimension-order}
 A\preceq B\quad\Longleftrightarrow\quad h_A\leq h_B\ \&\ w_A\leq w_B.
\end{equation}

We show that the set of dimension pairs is closed under
coordinatewise minima. It suffices to consider incomparable covers
$A,B$ with $h_A<h_B$ and $w_B<w_A$. Put $C=T_{h_A,w_B}$.
The occurrences of $B$ covering the top edge of $T$ start in row $0$.
Their first $h_A$ rows give a covering of the top $h_A$ rows of $T$
by $C$. Viewed as a word of columns, this strip has $A$ as a border.
Since $w_B<w_A$, Lemma~\ref{lem:cover-words-easy}(1) gives
$C\preceq A$. Consequently $C\preceq T$, and
\eqref{eq:s4-dimension-order} shows that $C=A\wedge B$. We have proved
\begin{equation}\label{eq:s4-meet}
 (h_{A\wedge B},w_{A\wedge B})
 =\bigl(\min(h_A,h_B),\min(w_A,w_B)\bigr).
\end{equation}
As $L$ is finite and has a greatest element, the meet of all common
upper bounds of any two elements is their join. Thus $L$ is a lattice.

Suppose that $A,B,C$ are pairwise incomparable elements of $L$.
After relabelling we have
\[
 h_A<h_B<h_C,\qquad w_A>w_B>w_C.
\]
By~\eqref{eq:s4-meet}, the dimensions of $A\wedge B$ and $B\wedge C$
are $(h_A,w_B)$ and $(h_B,w_C)$, respectively. Both meets are strictly
below $B$, and every common upper bound has height at least $h_B$ and
width at least $w_B$. By~\eqref{eq:s4-dimension-order},
\[
 B=(A\wedge B)\vee(B\wedge C).
\]
Hence $B$ is not join-irreducible, proving slimness.
\end{proof}

\subsection{A restriction on the dimensions of covers}
Suppose that two covers of $T$ have the same width. The vertical
translations by which the shorter picture covers the taller one
also work when both pictures are extended to the full width of $T$.

\begin{lemma}\label{lem:extension}
Suppose that $T_{r,w},T_{s,w}\preceq T$ and $r\leq s$. Then
\begin{equation}\label{eq:s4-extension}
 T_{r,v}\preceq T_{s,v}\qquad(1\leq v\leq w_T).
\end{equation}
In particular, if $T_{s,v}\preceq T$, then $T_{r,v}\preceq T$.
The analogous assertions hold with rows and columns interchanged.
\end{lemma}
\begin{proof}
By~\eqref{eq:s4-dimension-order}, $T_{r,w}\preceq T_{s,w}$.
Since the widths agree, all occurrences in this covering are vertical
translations. Let $J\subseteq[0\dots s-r]$ be the set of their starting
rows. The intervals $[i\dots i+r-1]$, $i\in J$, cover $[0\dots s-1]$.

The occurrences of $T_{s,w}$ covering the top edge of $T$ cover the
whole strip formed by its first $s$ rows. Each column of this strip
therefore equals some column of $T_{s,w}$. In every column the
initial segment of length $r$ occurs at each of the rows in $J$.
Using these starting rows in the first $v$ columns gives
\eqref{eq:s4-extension}. Transposition proves the assertion for rows.
\end{proof}

\subsection{The pentagon and an excluded sublattice}

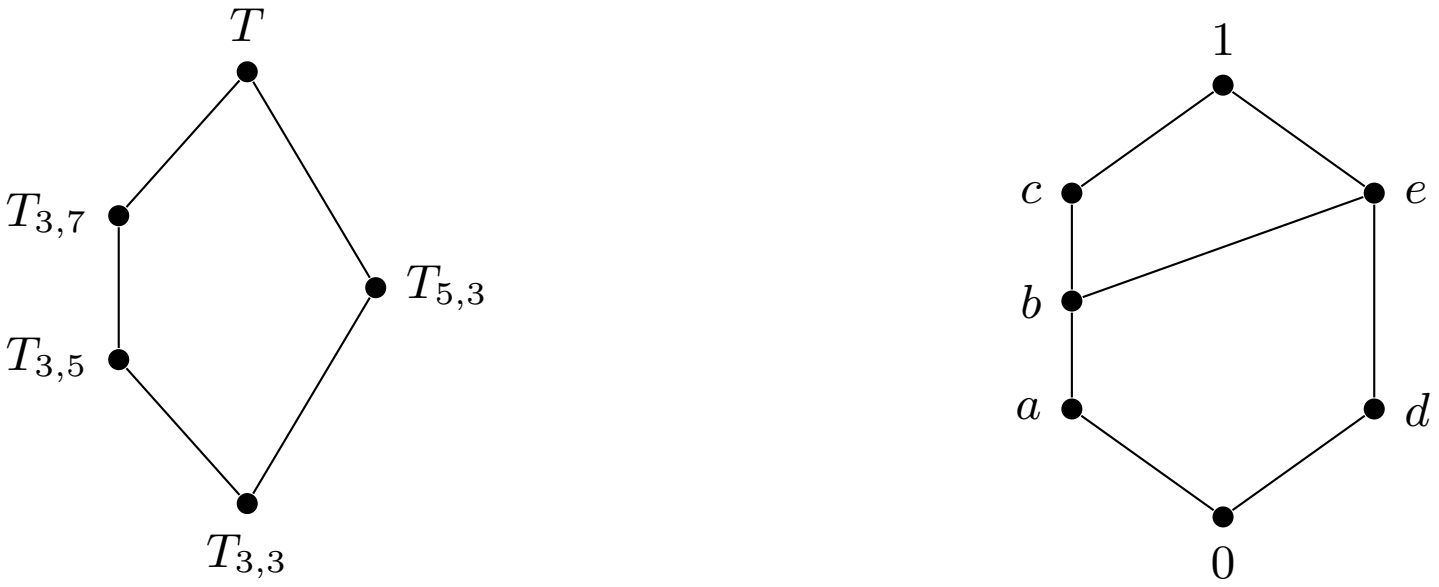
\begin{figure}[htbp]
\centering
\begin{minipage}[b]{.49\textwidth}
\centering
\begin{tikzpicture}[x=1cm,y=.68cm,
 dot/.style={circle,fill,inner sep=1.4pt},
 every label/.style={font=\small}]
\node[dot,label=below:$T_{3,3}$] (o) at (0,0) {};
\node[dot,label=left:$T_{3,5}$] (a) at (-.85,1.4) {};
\node[dot,label=left:$T_{3,7}$] (b) at (-.85,2.8) {};
\node[dot,label=right:$T_{5,3}$] (c) at (.85,2.1) {};
\node[dot,label=above:$T$] (t) at (0,4.2) {};
\draw (o)--(a)--(b)--(t);
\draw (o)--(c)--(t);
\end{tikzpicture}
\par\smallskip
\textup{(a)} A principal ideal isomorphic to $N_5$.
\end{minipage}\hfill
\begin{minipage}[b]{.49\textwidth}
\centering
\begin{tikzpicture}[x=1cm,y=.68cm,
 dot/.style={circle,fill,inner sep=1.4pt},
 every label/.style={font=\small}]
\node[dot,label=below:$0$] (o) at (0,0) {};
\node[dot,label=left:$a$] (a) at (-1,1.05) {};
\node[dot,label=left:$b$] (b) at (-1,2.1) {};
\node[dot,label=left:$c$] (c) at (-1,3.15) {};
\node[dot,label=right:$d$] (d) at (1,1.05) {};
\node[dot,label=right:$e$] (e) at (1,3.15) {};
\node[dot,label=above:$1$] (t) at (0,4.2) {};
\draw (o)--(a)--(b)--(c)--(t);
\draw (o)--(d)--(e)--(t);
\draw (b)--(e);
\end{tikzpicture}
\par\smallskip
\textup{(b)} The excluded sublattice.
\end{minipage}
\caption{The two lattices from Proposition~\ref{prop:two-examples}.}
\label{fig:s4-lattices}
\end{figure}

\begin{proposition}\label{prop:two-examples}
\textnormal{(1)}\ There is a binary picture $T$ for which
$\mathord\downarrow T$ is isomorphic to the pentagon $N_5$.

\textnormal{(2)}\ The seven-element slim lattice in
Figure~\ref{fig:s4-lattices}\textnormal{(b)} is not isomorphic to a
sublattice of $\mathord\downarrow T$ for any finite picture $T$.
\end{proposition}

\begin{proof}
\textbf{(1)}\ We work over $\{0,1\}$.
For $k\geq1$, we put $a_k=(01)^k0$. Consider the words of length $27$ given by
\[
 z=0^{27},\quad p=a_3a_3a_6,\quad r=a_3a_4a_5,\quad q=a_6a_3a_3.
\]
Let $T$ be the $(11\times27)$-picture whose successive rows are
\[
 z,p,z,p,z,r,z,q,z,q,z.
\]
We show that its covers are precisely
\begin{equation}\label{eq:s4-five-covers}
 T_{3,3},\quad T_{3,5},\quad T_{3,7},\quad T_{5,3},\quad T.
\end{equation}

Since $a_3$ covers $a_k$ for every $k\geq3$, it covers each of the
words $p,r,q$.
For each odd-numbered row of $T$, these occurrences give copies of $T_{3,7}$ covering that row and its two adjacent zero rows.
It follows that $T_{3,7}$ covers $T$.
Since both $a_1$ and $a_2$ cover $a_3$, the pictures $T_{3,3}$ and $T_{3,5}$ are also covers of $T$.

We verify that $T_{5,3}$ covers $T$.
Since $a_1=010$ covers both $p$ and $q$, copies of $T_{5,3}$ cover the first five rows and the last five rows of $T$.
It remains to cover row $5$, which is equal to $r$.
The words $p$ and $r$ differ only at positions $14$ and $15$.
Every occurrence of $010$ in $r$, except the occurrence starting at position $13$, also occurs at the same position in $p$.
The exceptional occurrence appears at position $13$ in $q$.
Since $010$ covers $r$, occurrences of $T_{5,3}$ starting in row $2$ or row $4$ cover every position in row $5$.
This proves that $T_{5,3}\preceq T$.

Now let $T_{h,w}$ be an arbitrary cover of $T$.
If $h=1$ or $w=1$, then $T_{h,w}$ contains only zeros, which is impossible.
The occurrence at the bottom-left corner shows that $h$ is odd, since the entries of column $1$ of $T$ alternate between $0$ and $1$.
The occurrence at the top-right corner shows that the prefix of $p$ of length $w$ is also a suffix of $p$.
The only such lengths are $1,3,5,7,27$.
Indeed, the only occurrences of $00$ in $p$ start at positions $6$ and $13$.
A proper prefix of length at least $8$ which is also a suffix would therefore have to start at position $7$ as a suffix.
Its length would be $20$, but then the occurrence of $00$ at position $13$ of the prefix would have no matching occurrence in the suffix.
Thus
\[
 h\in\{3,5,7,9,11\},\quad w\in\{3,5,7,27\}.
\]

If $w=27$ and $h\leq5$, then $T_{h,w}$ contains no row equal to $q$, and so it cannot cover $T$.
If $w=27$ and $h\in\{7,9\}$, then the unique row equal to $r$ forces every occurrence of $T_{h,w}$ to start in row $0$.
The last row of $T$ then remains uncovered.
Hence $w=27$ implies $T_{h,w}=T$.

Suppose that $w\in\{3,5,7\}$ and $h\geq7$.
An occurrence of $T_{h,w}$ covering position $(0,14)$ must start in row $0$.
Its second row is an alternating word.
Since $p(13)=p(14)=0$, this occurrence must start in column $14$.
But its row corresponding to row $5$ of $T$ starts with $0$, whereas $r(14)=1$.
This gives a contradiction.

Finally, suppose that $h=5$ and $w\in\{5,7\}$.
Every occurrence of $T_{h,w}$ starts in an even-numbered row, since otherwise its second row would lie in a zero row of $T$.
Consequently, an occurrence covering position $(5,14)$ must start in row $2$ or row $4$.
In the first case it would imply $p(14)=r(14)$, which is false.
In the second case the corresponding factors of $r$ and $q$ would have to be equal.
However, $r$ and $q$ disagree at positions $12$ and $16$.
Every interval of length at least $5$ containing position $14$ contains at least one of these two positions, which gives another contradiction.

We have obtained exactly the five covers in~\eqref{eq:s4-five-covers}.
By~\eqref{eq:s4-dimension-order}, their order is the one shown in Figure~\ref{fig:s4-lattices}(a).
Thus $\mathord\downarrow T\cong N_5$.
In particular, $T_{3,5}\vee T_{5,3}=T$, although the coordinatewise
maximum of their dimensions is $(5,5)$.

\smallskip

\textbf{(2)}\ Let $L$ be the $7$-element poset in Figure~\ref{fig:s4-lattices}(b).
Its order is generated by the chains
\[
 0<a<b<c<1,\quad 0<d<e<1,
\]
and the additional relation $b<e$.
Observe that $L$ is a lattice. 
Its nonzero join-irreducible elements are precisely $a,b,c,d$.
Thus $L$ is slim. We will use the equalities
\begin{equation}\label{eq:s4-obstruction}
 c\wedge d=0,\quad c\wedge e=b,\quad a\vee d=e.
\end{equation}

Suppose, towards a contradiction, that $L$ embeds as a sublattice
of $\mathord\downarrow T$ for some finite picture $T$.
We use capital letters for the images of its elements, with $O$
denoting the image of $0$. Besides the fact that this is an order
embedding, we use only the preservation of the two meets and the
join in~\eqref{eq:s4-obstruction}.
Since $C$ and $D$ are incomparable, after transposing $T$ if necessary, we may assume that
\[
 h_C>h_D,\quad w_C<w_D.
\]
The equality $C\wedge D=O$ and~\eqref{eq:s4-meet} give
\[
 h_O=h_D,\quad w_O=w_C.
\]
Since $O\prec A\prec B\prec C$, \eqref{eq:s4-dimension-order} implies
\[
 w_A=w_B=w_C,\quad h_D<h_A<h_B<h_C.
\]
Furthermore, $D\preceq E$ gives $w_E\geq w_D>w_C$.
The incomparability of $C$ and $E$ implies that $h_E<h_C$.
Applying \eqref{eq:s4-meet} to $C\wedge E=B$, we obtain $h_E=h_B$.

We apply Lemma~\ref{lem:extension} to $A$ and $B$, with $v=w_E$.
The picture
\[
 U=T_{h_A,w_E}
\]
covers $T_{h_B,w_E}=E$, and hence it covers $T$.
Its dimensions and~\eqref{eq:s4-dimension-order} show that
\[
 A\preceq U,\quad D\preceq U,\quad U\prec E,
\]
where the last relation is strict because $h_A<h_B=h_E$.
This contradicts $A\vee D=E$ from~\eqref{eq:s4-obstruction}.
\end{proof}

As a poset, the lattice in Figure~\ref{fig:s4-lattices}(b) is
isomorphic to the product $C_4\times C_2$ with the point $(2,2)$
deleted, numbering both chains from $1$. The deletion changes the
join of $(2,1)$ and $(1,2)$ from $(2,2)$ to $(3,2)$. By
Theorem~\ref{thm:realization} below, the full product occurs as a
lattice of covers. Hence the seven-element lattice does occur as
an induced subposet of a principal ideal.

\section{Common covers and down-sets of a grid}\label{subsect:chains}

For two finite pictures $G$ and $T$ we call
\[
 \tr_G(T)=\mathord\downarrow G\cap\mathord\downarrow T
\]
the \emph{trace} of $T$ on $G$. It is a down-set of
$\mathord\downarrow G$, but need not be directed.
For a finite poset $P$, let $\Down(P)$
denote the family of its down-sets, including the empty set.
We put $C_N=([1\dots N],\leq)$.

\begin{theorem}[Realization of common covers]\label{thm:realization}
For all $N,M\geq1$ there is a binary picture $G=G_{N,M}$ whose
covers form a grid $\mathord\downarrow G\cong C_N\times C_M$ and for which
\[
 \{\tr_G(T):T\text{ is a finite binary picture}\}
   =\Down(\mathord\downarrow G).
\]
\end{theorem}

\subsection{A picture with a grid of covers}
For $a,b\geq1$, let $R_{a,b}$ be the binary picture of height $2a+1$
and width $2b+1$ given by
\[
 R_{a,b}(i,j)=1\quad\Longleftrightarrow\quad
 \text{$i$ and $j$ are odd}.
\]
We take $G_{N,M}=R_{N,M}$.

\begin{lemma}\label{lem:reference-grid}
For all $N,M\geq1$,
\[
 \mathord\downarrow G_{N,M}
 =\{R_{a,b}:1\leq a\leq N,\ 1\leq b\leq M\}.
\]
Moreover, $R_{a,b}\preceq R_{c,d}$ iff $a\leq c$ and $b\leq d$.
\end{lemma}
\begin{proof}
A cover of $G_{N,M}$ is an upper-left prefix. It must contain a $1$,
so both dimensions are at least $2$. Since it also occurs at the
bottom and right edges, its last row and last column consist of zeros.
Both dimensions are therefore odd, and the cover is some $R_{a,b}$.

If $a\leq c$ and $b\leq d$, the occurrences of $R_{a,b}$ starting at
$(2i,2j)$, where $0\leq i\leq c-a$ and $0\leq j\leq d-b$, cover
$R_{c,d}$. The converse follows by comparing dimensions.
\end{proof}

\subsection{Prescribing the common covers}
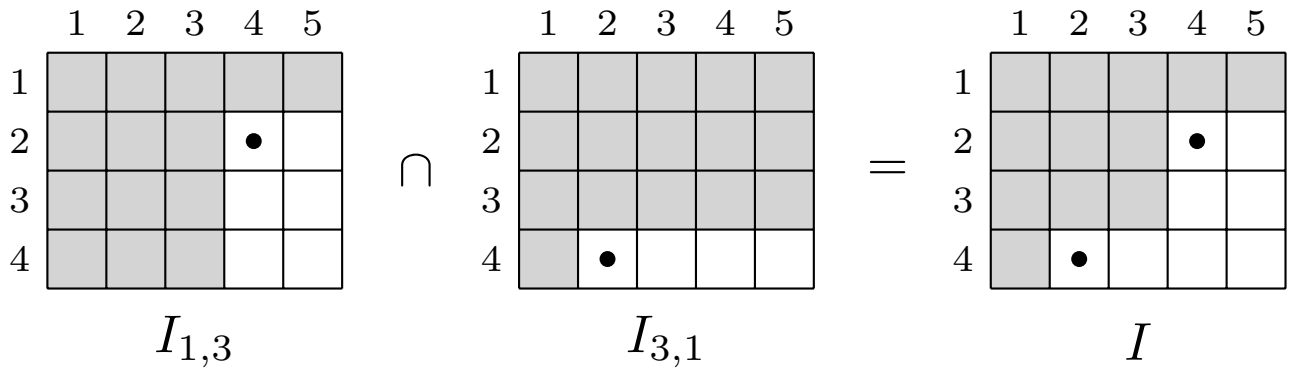
\begin{figure}[htbp]
\centering
\begin{tikzpicture}[x=.39cm,y=.39cm]
\foreach \off/\lab in {0/{I_{1,3}},8/{I_{3,1}},16/{I}}{
 \begin{scope}[shift={(\off,0)}]
 \ifnum\off=0
  \fill[black!17] (0,4) -- (5,4) -- (5,3) -- (3,3) -- (3,0) -- (0,0) -- cycle;
 \else
  \ifnum\off=8
   \fill[black!17] (0,4) -- (5,4) -- (5,1) -- (1,1) -- (1,0) -- (0,0) -- cycle;
  \else
   \fill[black!17] (0,4) -- (5,4) -- (5,3) -- (3,3) -- (3,1) -- (1,1) -- (1,0) -- (0,0) -- cycle;
  \fi
 \fi
 \draw[step=1,thin] (0,0) grid (5,4);
 \foreach \i in {1,...,4} \node[font=\scriptsize] at (-.47,4.5-\i) {$\i$};
 \foreach \j in {1,...,5} \node[font=\scriptsize] at (\j-.5,4.5) {$\j$};
 \ifnum\off=8\else \fill (3.5,2.5) circle[radius=1.5pt];\fi
 \ifnum\off=0\else \fill (1.5,.5) circle[radius=1.5pt];\fi
 \node at (2.5,-.9) {$\lab$};
 \end{scope}
}
\node at (6.25,2) {$\cap$};
\node at (14.25,2) {$=$};
\end{tikzpicture}
\caption{The shaded cells form down-sets of $C_4\times C_5$.
Dots mark the minimal elements of their complements.}
\label{fig:cuts}
\end{figure}

We identify $R_{a,b}\preceq G_{N,M}$ with $(a,b)$ and write
$P=C_N\times C_M$. For $0\leq r<N$ and $0\leq s<M$ put
\[
 I_{r,s}=\{(a,b)\in P:a\leq r\ \text{or}\ b\leq s\}.
\]
Thus $I_{r,s}$ is obtained by deleting the point $(r+1,s+1)$ and
all points above it. If $F$ is the set of minimal elements of
$P\setminus I$ for a down-set $I$, then
\begin{equation}\label{eq:cuts-intersection}
 I=\bigcap_{(r+1,s+1)\in F} I_{r,s}.
\end{equation}
For instance, the rightmost down-set in Figure~\ref{fig:cuts} has row lengths
$(5,3,3,1)$. The two minimal points of its complement are $(2,4)$
and $(4,2)$, giving $I=I_{1,3}\cap I_{3,1}$.

\begin{proof}[Proof of Theorem~\ref{thm:realization}]
By Lemma~\ref{lem:reference-grid}, it remains to realize every
down-set $I$ of $P$. We construct pictures $B_{r,s}$ with traces
$I_{r,s}$ and stack them to obtain the intersection
in~\eqref{eq:cuts-intersection}. Throughout the proof
$1\leq a\leq N$ and $1\leq b\leq M$.

Put $q_b=0(10)^b$. For positive integers $k_1,k_2,k_3$ let
\[
 w(k_1,k_2,k_3)=q_{k_1}q_{k_2}q_{k_3}.
\]
A \emph{run} of length $b$ in such a word consists of $b$ positions
occupied by $1$, with successive positions differing by $2$. A run is
\emph{common} to several words if the same positions form a run in
each of them. The word
$w(k_1,k_2,k_3)$ has three maximal runs, of lengths $k_1,k_2,k_3$.
The last position of one maximal run and the first position of the
next differ by $3$. Thus $q_b$ covers $w(k_1,k_2,k_3)$ iff
$b\leq\min\{k_1,k_2,k_3\}$.

For words $v_1,\ldots,v_t$ of this form and of the same length, let
$E(v_1,\ldots,v_t)$ be the picture whose rows $1,3,\ldots,2t-1$
are $v_1,\ldots,v_t$, respectively, and whose other rows consist of
zeros. Its height is $2t+1$. By a block we mean a consecutive segment of the list of
nonzero rows together with the intervening zero rows and the two
bounding zero rows. Thus consecutive blocks share one zero row.

Every factor of length $3$ of a word $v_i$ contains a $1$.
Since the first row of $R_{a,b}$ consists of $2b+1\geq3$ zeros,
an occurrence of $R_{a,b}$ must start in a zero row of
$E(v_1,\ldots,v_t)$. It uses $a$ consecutive nonzero rows and a
common run of length $b$ in these rows. Conversely, every such
choice gives an occurrence. Each $1$ in $v_i$ has a zero on either
side, so even a run which is not maximal gives a copy of $q_b$.

It suffices to cover the cells occupied by $1$. Their $3\times3$
neighborhoods cover the whole picture, and an occurrence of $R_{a,b}$
containing such a cell contains its entire neighborhood.

\smallskip
\noindent\emph{Construction of $B_{r,s}$.}
Put $U=w(M,M,2M)$ and $W=w(2M,M,M)$. Each auxiliary picture
$B_{r,s}$ will have width $8M+3$. Suppose first that $1\leq r<N$ and $1\leq s<M$.
We put $V_s=w(M,M+s,2M-s)$ and
\[
 B_{r,s}=E(\underbrace{U,\ldots,U}_{N},
           \underbrace{V_s,\ldots,V_s}_{r},
           \underbrace{W,\ldots,W}_{N}).
\]
We claim that
\begin{equation}\label{eq:cut}
 R_{a,b}\preceq B_{r,s}
 \quad\Longleftrightarrow\quad a\leq r\ \text{or}\ b\leq s.
\end{equation}

If $a>r$, an occurrence through a $1$ in the middle block must use
a row from one of the outer blocks, since the middle block has $r$
nonzero rows.

For positive integers $u\leq v$ of the same parity, write
\[
	[u,v]_2=\{u,u+2,\ldots,v-2,v\}.
\]
The positions occupied by $1$ are given by
\begin{align*}
 U:\quad&[1,2M-1]_2\cup[2M+2,4M]_2\cup[4M+3,8M+1]_2,\\
 V_s:\quad&[1,2M-1]_2\cup[2M+2,4M+2s]_2
                        \cup[4M+2s+3,8M+1]_2,\\
 W:\quad&[1,4M-1]_2\cup[4M+2,6M]_2\cup[6M+3,8M+1]_2.
\end{align*}

Consider the set
\[
 D_s=[4M+2,4M+2s]_2.
\]
These $s$ positions are occupied by $1$ in $V_s$ and $W$, and by $0$ in
$U$. The maximal common run of $1$-positions of $V_s$ and $W$ containing
any position from $D_s$ is exactly $D_s$.
Every other $1$-position of $V_s$ belongs to one of three common runs of
$U$ and $V_s$, of lengths $M,M,2M-s$. Each of these lengths is at least $M$.

If $a\leq r$, then each of the three blocks in $B_{r,s}$
can be covered separately by $R_{a,b}$. Each block contains at least $a$
nonzero rows, and each maximal horizontal run contains at least $b$ symbols $1$.

Suppose now that $a>r$ and $b\leq s$. The $U$-block and the $W$-block can again be
covered separately.
For a $1$-position outside $D_s$ in a $V_s$-row, choose $a$ consecutive
nonzero rows ending at this row. They belong to the $U$-block and the
$V_s$-block, so their common horizontal run containing this position has
length at least $M\geq b$.
For a position from $D_s$ in a $V_s$-row, choose instead $a$ consecutive
nonzero rows starting at this row. These rows belong to the $V_s$-block
and the $W$-block, and their common run $D_s$ has length $s\geq b$.
The blocks of $N$ nonzero rows on either side ensure that these choices are
possible. Hence every symbol $1$ is covered.

Conversely, suppose that $a>r$, $b>s$ and $R_{a,b}$ covers
$B_{r,s}$. Consider a position from $D_s$ in a $V_s$-row.
An occurrence covering this position cannot meet a $U$-row, since that
row has $0$ in the same column.
Since the middle block has only $r$ nonzero rows, the occurrence must
meet a $W$-row. Its horizontal run of $b$ symbols $1$ is therefore common
to $V_s$ and $W$ and contains the chosen position.
This contradicts $b>s$. We have proved~\eqref{eq:cut}.

\smallskip

It remains to verify~\eqref{eq:cut} when exactly one of $r,s$ is zero.
For $1\leq s<M$, put
\[
 B_{0,s}=E(\underbrace{w(s,M,3M-s),\ldots,w(s,M,3M-s)}_{N}).
\]
For $1\leq a\leq N$ and $1\leq b\leq M$, this picture is covered by
$R_{a,b}$ iff $b\leq s$. Indeed, the first maximal run has length $s$, while
the other two have length at least $M$.

For $1\leq r<N$, put
\[
 B_{r,0}=E(\underbrace{W,\ldots,W}_{N},
             \underbrace{U,\ldots,U}_{r},
             \underbrace{W,\ldots,W}_{N}).
\]
If $a\leq r$, then $R_{a,b}$ covers each of the three blocks
separately. Conversely, consider a symbol $1$ in column $2M+2$ of a middle
$U$-row. An occurrence containing it cannot meet either $W$-block,
since $W$ has $0$ in this column. It must therefore use at most $r$
nonzero rows. Thus~\eqref{eq:cut} holds also in these two cases.

\smallskip
\noindent\emph{Construction of $T_I$.}
If $I=\varnothing$, we take $T_I$ to be the one-cell picture with entry $0$.
If $I=P$, we take $T_I=G_{N,M}$. In the remaining cases let $F$
be as in~\eqref{eq:cuts-intersection}. Since $I$ is nonempty,
$(1,1)\notin F$. For each $(r+1,s+1)\in F$ take the corresponding
picture $B_{r,s}$. Concatenate their lists of nonzero rows in any
order and apply $E$ to the resulting list. This amounts to stacking
the pictures and identifying consecutive zero boundary rows.
Denote the resulting picture by $T_I$.

If $(a,b)\in I$, then $R_{a,b}$ covers each constituent by~\eqref{eq:cut},
so it covers $T_I$. If $(a,b)\notin I$, choose $(r+1,s+1)\in F$
with $a>r$ and $b>s$. When $r=0$, a $1$ in the first maximal run
of a row of $B_{0,s}$ remains uncovered, since this run is too short.

When $r>0$, take the cell in a middle row of $B_{r,s}$ used to prove
necessity in~\eqref{eq:cut}. An occurrence through this cell uses at
most $N$ consecutive nonzero rows, whereas on either side of the
middle block there are $N$ nonzero rows of the same constituent.
Thus the occurrence would lie entirely in $B_{r,s}$, where we have
already excluded it. It follows that $\tr_{G_{N,M}}(T_I)=I$ under
our identification, proving the theorem.
\end{proof}

For a nonempty proper down-set $I$, put $k=|F|$. Each constituent
uses at most $3N-1$ nonzero rows, so the realizing picture has width
$8M+3$ and height at most $(6N-2)k+1$. Since $F$ is an antichain,
$k\leq\min(N,M)$.

\subsection{Counting traces and embedding finite posets}

\begin{corollary}\label{cor:count}
Suppose that the covers of a finite picture $G$ have $N$ distinct
heights and $M$ distinct widths. Then
\[
 \left|\{\tr_G(T):T\in\mathcal C^2_\Sigma\}\right|
 \leq \binom{N+M}{N}.
\]
Equality is attained for every $N,M\geq1$, even over the binary alphabet.
\end{corollary}
\begin{proof}
Replace each height and each width by its rank among the heights
and widths, respectively. By Theorem~\ref{thm:slim}, this identifies
$\mathord\downarrow G$ with an induced subposet $Q$ of $C_N\times C_M$.
Each down-set of $Q$ is recovered from its downward closure in the
grid by intersecting with $Q$. Thus there are at most as many traces
as down-sets of the grid. The latter are counted by the paths along
their boundaries, each with $N$ vertical steps and $M$ horizontal
steps. This gives the stated bound. For $G=G_{N,M}$ every such
down-set occurs by Theorem~\ref{thm:realization}.
\end{proof}

Common covers also allow us to prescribe arbitrary comparabilities
between two antichains.

\begin{corollary}\label{cor:two-levels}
Every finite poset containing no three-element chain is isomorphic
to an induced subposet of $\mathcal C^2_{\{0,1\}}$.
\end{corollary}
\begin{proof}
Let $P$ be such a poset, let $A$ be its set of minimal elements and
put $B=P\setminus A$. Both $A$ and $B$ are antichains. We may assume
$n=|P|>0$. Choose an antichain $\{Q_x:x\in P\}$ in
$\mathord\downarrow G_{n,n}$, for instance the pictures
$R_{i,n+1-i}$, $1\leq i\leq n$, in any order.

Represent each $x\in A$ by $Q_x$. For $y\in B$,
Theorem~\ref{thm:realization} gives a picture $T_y$ whose trace is
the down-set generated by
\[
 \{Q_y\}\cup\{Q_x:x\in A,\ x<y\}.
\]
Thus $Q_x\preceq T_y$ iff $x<y$ for $x\in A$. The additional element
$Q_y$ covers $T_y$ but covers no $T_z$ for $z\in B\setminus\{y\}$,
and it is incomparable with every $Q_x$ for $x\in A$. By transitivity,
$T_y$ lies below neither another $T_z$ nor any $Q_x$ with $x\in A$.
This gives the required induced subposet.
\end{proof}

\section{The first-order theory of the covering order}\label{sec:undec}

We consider the structure of all finite pictures over $\Sigma$ in
the language with a single binary relation symbol $\preceq$.

\begin{theorem}\label{thm:undec}
For every finite alphabet $\Sigma$ with $|\Sigma|\geq2$, the
first-order theory of $\mathcal C^2_\Sigma$ is undecidable.
\end{theorem}

Using Theorem~\ref{thm:realization}, we give a first-order
interpretation of the finite lattices
\[
 Y_{N,M}=(\Down(C_N\times C_M),\subseteq)
\]
in the covering order. A picture $T$ represents the down-set
$\tr_g(T)$, where the parameter $g$ satisfies a first-order condition
expressed in terms of $\preceq$ alone. We then interpret arithmetic
up to $\min(N,M)$ in $Y_{N,M}$ by formulas independent of $N$ and $M$.

\subsection{Recovering the lattice of down-sets}\label{subsect:FO}

For a picture $g$ put $D=\mathord\downarrow g$. By
Theorem~\ref{thm:slim}, $D$ is a finite lattice. All lattice
operations below are taken in $D$. For example, $z=x\vee y$ means
that $z\in D$ is an upper bound of $x,y$ and $z\preceq t$ for every
upper bound $t\in D$ of $x,y$. Hence the operations are first-order
definable with parameter $g$.

Let $o$ be the least element of $D$. The formula $\Grid(g)$ says
that there are $a,b\in D\setminus\{o\}$ satisfying the following
conditions.

\begin{enumerate}
\item $\mathord\downarrow a$ and $\mathord\downarrow b$ are chains.
\item $x=(x\wedge a)\vee(x\wedge b)$ for every $x\in D$.
\item $(u\vee v)\wedge a=u$ and $(u\vee v)\wedge b=v$ whenever
      $u\preceq a$ and $v\preceq b$.
\end{enumerate}

We have $\Grid(g)$ iff $D\cong C_N\times C_M$ for some $N,M\geq2$.
Under conditions (1)--(3) the maps
\[
 (u,v)\mapsto u\vee v,\qquad
 x\mapsto(x\wedge a,x\wedge b)
\]
are mutually inverse order-preserving maps between
$(\mathord\downarrow a)\times(\mathord\downarrow b)$ and $D$.
Conversely, in a product of two chains one takes $a$ and $b$ to be the
greatest elements of its two coordinate chains.

We next express that every down-set of $D$ is a trace on $g$.
As $D$ is finite and every principal down-set of $D$ is a trace,
it suffices to require the empty trace and closure under binary
unions. Accordingly, let $\Good(g)$ be the conjunction of
$\Grid(g)$ and the two formulas
\begin{align}
 &\exists t\,\forall x\bigl(x\preceq g\ \longrightarrow\ x\npreceq t\bigr),
       \label{eq:empty-trace}\\
 &\forall u\,\forall v\,\exists w\,\forall x\Bigl(x\preceq g\ \longrightarrow\
 \bigl(x\preceq w\ \longleftrightarrow\
              (x\preceq u\ \text{or}\ x\preceq v)\bigr)\Bigr).
       \label{eq:union-traces}
\end{align}
Equality and inclusion of traces are expressed by the relations
\begin{align*}
 T\equiv_g S\quad&\Longleftrightarrow\quad
 \forall x\preceq g\ (x\preceq T\longleftrightarrow x\preceq S),\\
 T\sqsubseteq_g S\quad&\Longleftrightarrow\quad
 \forall x\preceq g\ (x\preceq T\longrightarrow x\preceq S).
\end{align*}

\smallskip

\begin{lemma}\label{lem:young-interpretation}
If $\Good(g)$ holds and $\mathord\downarrow g\cong C_N\times C_M$, then
the quotient of the set of all finite pictures by $\equiv_g$,
ordered by $\sqsubseteq_g$, is isomorphic to the lattice
\[
 Y_{N,M}=(\Down(C_N\times C_M),\subseteq).
\]
Moreover, $\Good(G_{N,M})$ holds for all $N,M\geq2$.
\end{lemma}
\begin{proof}
Every trace on $g$ is a down-set of $D=\mathord\downarrow g$.
For every $x\in D$, the trace $\tr_g(x)$ is $\mathord\downarrow x$.
Every nonempty down-set of the finite poset $D$ is a finite union of
such principal down-sets. By~\eqref{eq:empty-trace}
and~\eqref{eq:union-traces}, every down-set of $D$ therefore equals
$\tr_g(T)$ for some picture $T$.
The map sending the equivalence class of $T$ to $\tr_g(T)$ gives the
required isomorphism.
Finally, Theorem~\ref{thm:realization} gives $\Good(G_{N,M})$
for all $N,M\geq2$. Indeed, even binary pictures realize all the
down-sets, and allowing additional letters still gives only down-sets.
\end{proof}

\subsection{Arithmetic in finite lattices of partitions}\label{subsect:fin}

The rightmost down-set in Figure~\ref{fig:cuts} is the Young diagram of the
partition $(5,3,3,1)$. In general, in a down-set $I$ of
$C_N\times C_M$ the $i$-th row is an initial segment of $C_M$, of
length
\[
 \lambda_i=|\{j:(i,j)\in I\}|.
\]
Each row is contained in the preceding one, and the row lengths
determine $I$. Thus $Y_{N,M}$ consists of the partitions
\[
 \lambda=(\lambda_1,\ldots,\lambda_N),\qquad
 M\geq\lambda_1\geq\cdots\geq\lambda_N\geq0,
\]
ordered coordinatewise. We omit terminal zeros and denote the empty
partition by $0$. These diagrams form a down-set of Young's lattice.
In particular, the immediate predecessors of a diagram in $Y_{N,M}$
are obtained by removing one corner cell.

Our definitions are related to those of Wires~\cite{W22} for Young's
lattice. Here all witnessing diagrams must fit in the given
rectangle. We use a staircase to compare the length of a row with the
height of a column, consecutive parts to define addition, and equally
spaced parts to define multiplication.

\begin{lemma}\label{lem:bounded-arithmetic}
After choosing an ordering of the two immediate successors of the unique
atom in $Y_{N,M}$, there are uniform first-order definitions in $Y_{N,M}$ of the set
$\{0,\ldots,K\}$ and the relations
\[
 \{(a,b,c):a+b=c\leq K\},\quad
 \{(a,b,c):a\cdot b=c,\ a,b,c\leq K\},
 \qquad K=\min\{N,M\},
\]
for all $N,M\geq2$.
The elements representing $0$ and $1$ are definable as well.
\end{lemma}
\begin{proof}
In the proof, $\leq$ denotes the order of the lattice $Y_{N,M}$, and $<$ is the corresponding strict
order. A relation saying that one element is an immediate predecessor
of another is first-order definable from $<$.
The least element is $0$, and the unique atom is $e=(1)$.
There are exactly two elements having $e$ as an immediate predecessor,
namely $p=(2)$ and $q=(1,1)$.
We choose an ordering of these two elements.
Interchanging them corresponds to transposing partitions and
interchanging $N$ and $M$. Thus we may assume that $p=(2)$ and $q=(1,1)$.

We define
\[
 \Row(x)\ \Longleftrightarrow\ q\nleq x,\qquad
 \Col(x)\ \Longleftrightarrow\ p\nleq x.
\]
The rows form the chain $(0),(1),\ldots,(M)$, where $(0)=0$.
The columns form the chain $0,(1),(1,1),\ldots,(1,\ldots,1)$ of heights
from $0$ to $N$.
In what follows, all quantification over rows or columns is shorthand for
quantification restricted by $\Row$ or $\Col$.

For each distinct positive part of a partition there is one removable
corner, at the end of the last row of that length. Hence a nonzero
partition is a rectangle iff it has a unique immediate predecessor.
The height $\Ht(\lambda)$ of a partition $\lambda$ is represented by the
greatest column below $\lambda$.
Similarly, its width is represented by the greatest row below it.
For a positive column $c$ of height $i$ and a positive row $r=(k)$,
let $\Rect(c,r)$ be the unique rectangle of height $i$ and width $k$.
It is the partition $(k,\ldots,k)$ with $i$ parts and belongs to
$Y_{N,M}$ since $i\leq N$ and $k\leq M$.
If either argument is zero, put $\Rect(c,r)=0$.
The graphs of the functions $\Ht$ and $\Rect$ are first-order definable.

For a positive column $c$ of height $i$, let $L_\lambda(c)$ be the
greatest row $r$ such that $\Rect(c,r)\leq\lambda$.
Then $L_\lambda(c)=(\lambda_i)$, also when $\lambda_i=0$.
This is again a definable function.
As usual, we use the introduced function symbols only as abbreviations for their
definable graphs.

We put
\[
 \Part(\lambda,r)\ \Longleftrightarrow\
 \Row(r)\ \&\ r>0\ \&\
 \exists c\bigl(\Col(c)\ \&\ c>0\ \&\ L_\lambda(c)=r\bigr).
\]
Thus $\Part(\lambda,r)$ says that $r$ is a positive part of $\lambda$.
Let $\Dist(\lambda)$ say that all positive parts of $\lambda$ are
pairwise distinct, as expressed by
\[
 \forall c,d\in\Col\setminus\{0\}\
 \bigl(L_\lambda(c)=L_\lambda(d)>0\ \longrightarrow\ c=d\bigr).
\]

For a row $r$ and a column $c$, we define $\Eq(r,c)$ by the existence of a
partition $\lambda$ such that
\[
 \Dist(\lambda) \ \&\  \Ht(\lambda)=c \ \&\ 
 \forall s\in\Row\
 \bigl(\Part(\lambda,s)\longleftrightarrow 0<s\leq r\bigr).
\]
If $r=(n)$, the only possible witness is the staircase
$(n,n-1,\ldots,1)$, which has height and width $n$ and fits in
the rectangle iff $n\leq\min\{N,M\}$. For $n=0$ we take the empty
partition.
Consequently, $\Eq(r,c)$ holds iff the width of $r$ equals the height
of $c$.
The formula
\[
 \Num(r)\ \Longleftrightarrow\
 \Row(r)\ \&\ \exists c\bigl(\Col(c)\ \&\ \Eq(r,c)\bigr)
\]
therefore defines exactly the rows $(0),(1),\ldots,(K)$.
These rows form the domain of the interpretation, with $0$ and $e$
representing the numbers $0$ and $1$.

Define $\Add(x,y,z)$ by requiring $\Num(x)$, $\Num(y)$, $\Num(z)$,
$x\leq z$, and the existence of a partition $\lambda$ and a column $c$
such that
\[
 \Dist(\lambda) \ \&\ \Eq(y,c) \ \&\  \Ht(\lambda)=c \ \&\ 
 \forall s\in\Row\
 \bigl(\Part(\lambda,s)\longleftrightarrow x<s\leq z\bigr).
\]
If $x=(a)$ and $z=(d)$, the witness is necessarily
$(d,d-1,\ldots,a+1)$ and has height $d-a$.
Thus, for $0\leq a,b,d\leq K$,
\begin{equation}\label{eq:addition}
 \Add((a),(b),(d))\quad\Longleftrightarrow\quad a+b=d.
\end{equation}
For the converse, the indicated witness fits in the $N\times M$
rectangle, because its height is $b\leq K\leq N$ and its width is at
most $d\leq K\leq M$. This includes the case $b=0$.

Let $\Adj_\lambda(s,t)$ say that $s,t$ are positive parts of $\lambda$,
$s<t$, and no positive part of $\lambda$ lies strictly between them.
To define $\Mult(x,y,z)$, first require
$\Num(x)$, $\Num(y)$, and $\Num(z)$.
If $x=0$ or $y=0$, require $z=0$.
If $x>0$ and $y>0$, require a partition $\lambda$ and a column $c$ such
that
\[
 \Dist(\lambda) \ \&\  \Eq(y,c) \ \&\  \Ht(\lambda)=c.
\]
In addition, require $x$ and $z$ to be the least and greatest
positive parts of $\lambda$, respectively, and impose the condition
\[
 \forall s,t\in\Row\
 \bigl(\Adj_\lambda(s,t)\longrightarrow\Add(s,x,t)\bigr).
\]
The assertions about the least and greatest parts
include $\Part(\lambda,x)$ and $\Part(\lambda,z)$.
If $x=(a)$ and $y=(b)$ are positive, these conditions say that $\lambda$
has exactly $b$ distinct positive parts, starting with $a$ and increasing
by $a$. Hence its greatest part is $a\cdot b$.
Conversely, if $a,b>0$ and $a\cdot b=d\leq K$, the partition given by
\[
 \lambda_i=(b+1-i)a\qquad(1\leq i\leq b)
\]
is a witness. It has height $b\leq N$ and width $d\leq M$.
All additions used in its definition have arguments and values at most
$d\leq K$, so~\eqref{eq:addition} applies to each of them.
We conclude that, for $0\leq a,b,d\leq K$,
\[
 \Mult((a),(b),(d))\quad\Longleftrightarrow\quad a\cdot b=d.\qedhere
\]
\end{proof}

\medskip

\subsection{The reduction}

\begin{proof}[Proof of Theorem~\ref{thm:undec}]
By~\cite{DPR61,M70}, the following form of Hilbert's Tenth Problem
is undecidable. Given a finite system of equations using addition,
multiplication and the constants $0,1$, determine whether it has
a solution in $\omega$. By introducing variables for intermediate values, we
may assume that each equation has one of the forms
$x+y=z$, $x\cdot y=z$, $x=y$, $x=0$, or $x=1$.

Given such a system $S$, we effectively construct a sentence
$\varphi_S$ in the language $\{\preceq\}$.
The sentence asserts that there exists $g$ satisfying $\Good(g)$ and
that in the quotient from Lemma~\ref{lem:young-interpretation} there
are two distinct immediate successors $p,q$ of its unique atom,
taken in this order, and a tuple of elements satisfying $\Num$,
one for each variable of $S$. Each equation of $S$ is replaced by the corresponding formula
from Lemma~\ref{lem:bounded-arithmetic}, with $0$ and the unique atom
representing its constants.
Finally, we replace equality and order in the quotient by
$\equiv_g$ and $\sqsubseteq_g$ and expand all definitional abbreviations.
All parameters are quantified, so $\varphi_S$ is a sentence in the original
language of the covering order.

Suppose that $S$ has a solution. Choose $K\geq2$ at least as large as
every value in this solution, including the intermediate variables.
By Lemma~\ref{lem:young-interpretation}, the picture $G_{K,K}$ satisfies
$\Good(G_{K,K})$ and its trace quotient is $Y_{K,K}$.
Lemma~\ref{lem:bounded-arithmetic} then gives a witnessing assignment
for $\varphi_S$.
Conversely, if $\mathcal{C}^2_\Sigma\models\varphi_S$, its witnessing parameter $g$
gives a quotient $Y_{N,M}$ for some $N,M\geq2$.
By Lemma~\ref{lem:bounded-arithmetic}, the interpreted assignment is an
actual solution of $S$ over $\omega$.
Thus
\[
 \mathcal{C}^2_\Sigma\models\varphi_S
 \quad\Longleftrightarrow\quad
 S\text{ has a solution over }\omega.\qedhere
\]
\end{proof}

\section{Coverability of infinite words and pictures}\label{sect:index-sets}

Throughout this section $\Sigma=\{0,1\}$. We study finite covers of
infinite words and pictures given by programs which compute the
letter at each position.

A right-infinite word is a map $\alpha\colon\omega\to\Sigma$.
A nonempty finite word $u$ \emph{covers} $\alpha$ if each position of
$\alpha$ belongs to an occurrence of $u$ in $\alpha$. We also say that
$\alpha$ is \emph{$u$-quasiperiodic}. We call $\alpha$
\emph{periodic} if $\alpha=v^\omega$ for some nonempty finite word
$v$, \emph{quasiperiodic} if it has a finite cover, and
\emph{multi-scale quasiperiodic} if it has covers of arbitrarily large
length~\cite{Marcus-04,MM-06}. We use the same covering convention
for bi-infinite words $\beta\colon\mathbb Z\to\Sigma$.

An infinite picture is a map $\alpha\colon\mathbb Z^2\to\Sigma$.
It is \emph{$w$-coverable} if each cell lies in a translate of the
finite picture $w$ occurring in $\alpha$. It is \emph{coverable}
if some such $w$ exists and \emph{multi-scale coverable} if for each
$n$ there is a cover $A$ with both $h_A>n$ and $w_A>n$
\cite{Gamard-19}.

\subsection{Programs and index sets}\label{subsect:prelim-index}
Every primitive recursive function can be computed by a program
using only bounded loops~\cite{MeyerRitchie1967,BDKM-19}.
Fix a standard effective enumeration $(p_e)_{e\in\omega}$ of the
unary primitive recursive functions with values in $\{0,1\}$. For
instance, one can enumerate primitive recursive definitions and
reduce their outputs modulo $2$. The index $e$ describes the word
$i\mapsto p_e(i)$ or, for a fixed primitive recursive bijection
$\gamma\colon\mathbb Z^2\to\omega$ with primitive recursive inverse,
the picture $(i,j)\mapsto p_e(\gamma(i,j))$. We use the usual
coding of integers by natural numbers.

For a class $\mathcal K$ of words or pictures, its \emph{index set}
$\Ind(\mathcal K)$ consists of the indices describing members of
$\mathcal K$. See~\cite{Odi-92,Soare-16} for background on the
arithmetical hierarchy and
\cite{GK-02,CK-06,FHM-14} for the use of index sets in classification
problems.

A set of indices is $\Pi^0_1$, $\Sigma^0_2$ or $\Pi^0_3$ if membership
can be expressed, respectively, by a formula of the form
\[
 \forall i\,R(e,i),\quad
 \exists u\,\forall i\,R(e,u,i),\quad
 \forall n\,\exists u\,\forall i\,R(e,n,u,i),
\]
where the predicate in each formula is computable and finite objects
are coded by natural numbers. A set $A$ is \emph{many-one reducible}
to $B$ if a total computable function $f$ satisfies
$x\in A\Longleftrightarrow f(x)\in B$ for every $x$.
A set is \emph{$\Gamma$-complete} if it belongs to $\Gamma$ and
every set in $\Gamma$ is many-one reducible to it.

For a fixed position $i$ and a proposed cover $u$, we can check
whether $i$ lies in an occurrence of $u$. Only finitely many starting
positions are possible, in either dimension. Write $C(e,u,i)$ for
this computable predicate, coding a pair of coordinates by $i$ in
the case of pictures. Put $\rho(u)=|u|$ for a word and
$\rho(u)=\min(h_u,w_u)$ for a picture. Table~\ref{tab:complexity}
gives the upper bounds directly. We prove below that all three are
sharp, both for words and for pictures.

\begin{table}[htbp]
\centering
\small
\caption{Covering conditions for primitive recursive words and pictures.
The variable $u$ ranges over nonempty finite patterns.}
\label{tab:complexity}
\renewcommand{\arraystretch}{1.23}
\begin{tabular}{@{}lll@{}}
\hline
Property & Condition on the index $e$ & Complexity\\
\hline
Prescribed cover $u$ & $\forall i\, C(e,u,i)$ & $\Pi^0_1$-complete\\
Some cover & $\exists u\,\forall i\, C(e,u,i)$ & $\Sigma^0_2$-complete\\
Multi-scale & $\forall n\,\exists u\,\forall i\,(\rho(u)>n\ \&\ C(e,u,i))$ & $\Pi^0_3$-complete\\
\hline
\end{tabular}
\end{table}

Let $(W_e)_{e\in\omega}$ be a standard enumeration of the computably
enumerable (c.e.) subsets of $\omega$, with increasing finite
approximations $W_e^s\subseteq[0\dots s]$ whose codes are primitive
recursive in $e,s$.

We use the sets
\[
 \mathrm{FIN}=\{e:W_e\text{ is finite}\},\qquad
 \mathrm{COINF}=\{e:\omega\setminus W_e\text{ is infinite}\}.
\]
They are $\Sigma^0_2$-complete and $\Pi^0_3$-complete, respectively
\cite[Theorems~4.3.2 and~4.3.3]{Soare-16}.

All stage operations below are primitive recursive on codes of finite
words and pictures, uniformly in $e$. To see that the lengths also
admit a uniform primitive recursive bound, let $L_s$ be the length
of the word at stage $s$. In Theorem~\ref{thm:ind-sets-easy}(1) we
have $L_s\leq (2|u|-1)s$. In all the other word constructions
$L_0\leq3$ and
\[
 L_{s+1}\leq (2s+7)L_s,
\]
since at most $(s+3)L_s$ letters are added on either side.
At each step we add at least one letter on the right for a
right-infinite word and on both sides for a bi-infinite word.
The letter at position $i$ is therefore determined by stage $|i|+1$.
In Proposition~\ref{prop:index-sets-2d}(1) the coordinates of the
rectangle containing a given cell determine its stage directly.
Thus the words and pictures are primitive recursive uniformly in $e$,
and their indices can be obtained effectively.

\subsection{Covers of right-infinite words}
If $p$ covers a right-infinite or bi-infinite word, then every
factor of length $2|p|-1$ contains an occurrence of $p$, since any
occurrence covering the middle position lies entirely in that factor.

\begin{theorem}\label{thm:ind-sets-easy}
\textnormal{(1)}\ For every nonempty finite binary word $u$, the
index set of the class $\mathrm{Cov}_u$ of $u$-quasiperiodic
right-infinite words is $\Pi^0_1$-complete.

\textnormal{(2)}\ The index set of the class $\mathrm{Per}$ of
periodic right-infinite words is $\Sigma^0_2$-complete.

\textnormal{(3)}\ The index set of the class $\mathrm{QP}$ of
quasiperiodic right-infinite words is $\Sigma^0_2$-complete.
\end{theorem}
\begin{proof}
The upper bounds for (1) and (3) follow from
Table~\ref{tab:complexity}. For (2) we use
$\exists n\geq1\,\forall i\,(p_e(i+n)=p_e(i))$.

\smallskip
\textbf{(1)}\ Let $Y$ be a $\Pi^0_1$ set. Fix an increasing
primitive recursive approximation $(U^s)_{s\in\omega}$ to the c.e.\
set $U=\omega\setminus Y$. Put $n=|u|$ and choose a letter $c$ such
that $u\ne c^n$. Starting with the empty word $\alpha_e[0]$, put
\[
 \alpha_e[s+1]=
 \begin{cases}
  \alpha_e[s]\,u,&e\notin U^s,\\
  \alpha_e[s]\,c^{2n-1},&e\in U^s.
 \end{cases}
\]
If $e\in Y$, the resulting word $\alpha_e=\lim_s\alpha_e[s]$ is
$u^\omega$. Otherwise it contains $c^{2n-1}$, a factor in which $u$
cannot occur. Thus $e\in Y$ iff $\alpha_e$ is covered by $u$.

\smallskip
\textbf{(2) and (3)}\ We give a single reduction of $\mathrm{FIN}$
to both index sets. Start with $\alpha_e[0]=1$ and put
\[
 \alpha_e[s+1]=
 \begin{cases}
  \alpha_e[s]\,\alpha_e[s],&W_e^{s+1}=W_e^s,\\
  \alpha_e[s]\,10^{s+1},&W_e^{s+1}\ne W_e^s.
 \end{cases}
\]
If $W_e$ is finite, then from some stage $s_0$ on we only double
the current word. Hence $\alpha_e=(\alpha_e[s_0])^\omega$ is periodic
and in particular quasiperiodic. If $W_e$ is infinite, $\alpha_e$
contains both a $1$ and arbitrarily long blocks of zeros. By the
observation preceding the theorem, any finite cover would consist
entirely of zeros and could not cover the $1$. This proves both
lower bounds.
\end{proof}

\subsection{Covers at arbitrarily large scales}
In the reduction for multi-scale quasiperiodicity all words have
the cover $010$. We use two ways of extending a word while retaining
a given cover.

Suppose that $u$ begins and ends with $0$ and contains a $1$.
Let $u^{[-]}$ be obtained by deleting the first letter of $u$ and put
$D(u)=u\,u^{[-]}$. The two copies of $u$ overlapping in their
common letter $0$ cover $D(u)$. Also, $u$ covers each power of $u$.
However,
\begin{equation}\label{eq:obstruction-word}
 D(u)\text{ is not a factor of }u^\omega.
\end{equation}
Indeed, put $m=|u|$. If $D(u)$ occurred in $u^\omega$, then by
periodicity we would have, for $0\leq i<m-1$,
\[
 u(i)=D(u)(i)=D(u)(i+m)=u^{[-]}(i)=u(i+1).
\]
This would make $u$ constant, contrary to our choice of $u$.

\begin{theorem}\label{thm:ind-sets-hard}
The index set of the class $\mathrm{MSQ}$ of multi-scale
quasiperiodic right-infinite words is $\Pi^0_3$-complete.
\end{theorem}
\begin{proof}
The upper bound follows from Table~\ref{tab:complexity}. We reduce
$\mathrm{COINF}$ to $\Ind(\mathrm{MSQ})$.

Let $\ell_{n,e}(s)$ be the $(n+1)$-st least element of
$\omega\setminus W_e^s$. Since $W_e^s\subseteq[0\dots s]$, we have
$\ell_{n,e}(s)\leq s+n+1$. Define the primitive recursive function
\[
 f_e(s)=\min\bigl(\{n\leq s:\ell_{n,e}(s+1)\ne\ell_{n,e}(s)\}
                       \cup\{s\}\bigr).
\]
Then
\begin{equation}\label{equ:ind-sets-01}
 e\in\mathrm{COINF}\quad\Longleftrightarrow\quad f_e(s)\longrightarrow\infty.
\end{equation}
If the complement of $W_e$ is infinite, then for each $n$ the values
$\ell_{i,e}(s)$, $i\leq n$, eventually stabilize, so $f_e(s)>n$ for
all sufficiently large $s$. If $|\omega\setminus W_e|=k<\infty$,
then $\ell_{i,e}(s)$ stabilizes for every $i<k$, whereas
$\ell_{k,e}(s)$ tends to infinity. It follows that $f_e(s)\geq k$
for all sufficiently large $s$ and $f_e(s)=k$ infinitely often.

\smallskip
\noindent\emph{Construction.}
At stage $s$ we keep a list $u_0[s],\ldots,u_{d[s]}[s]$
of covers of the finite prefix $\alpha_e[s]$. Their lengths are
strictly increasing and the last word in the list is $\alpha_e[s]$. We start with
$d[0]=0$ and $u_0[0]=\alpha_e[0]=010$.
At stage $s+1$ put $m=\min(d[s],f_e(s))$ and define
\[
 \alpha_e[s+1]=\alpha_e[s]\,D(u_m[s])\,(u_m[s])^{s+1}.
\]
Retain $u_i[s+1]=u_i[s]$ for $i\leq m$, discard all higher entries,
and append the new word $u_{m+1}[s+1]=\alpha_e[s+1]$ to the list.
Thus $d[s+1]=m+1$. Put $\alpha_e=\lim_s\alpha_e[s]$.

Every word on the list begins and ends with $0$ and contains a $1$.
Moreover, $u_i[s]$ covers $u_j[s]$ whenever $i\leq j\leq d[s]$.
For the induction step, each retained word covers both $\alpha_e[s]$
and $u_m[s]$. Since $u_m[s]$ covers both new factors, the retained
word covers their concatenation with $\alpha_e[s]$.

\smallskip
\noindent\emph{Verification.}
Suppose that $f_e(s)\geq k$ for all $s\geq s_0$. For $s\geq s_0$,
as long as $d[s]<k$, we have $d[s+1]=d[s]+1$. Once $d[s]\geq k$,
we have $m\geq k$ and $d[s+1]=m+1\geq k+1$. Hence the word at
level $k$ is retained at every subsequent stage.

If $e\in\mathrm{COINF}$, this applies to every $k$
by~\eqref{equ:ind-sets-01}. The eventual value of $u_k[s]$ has
length at least $k+3$ and covers all subsequent prefixes
$\alpha_e[s]$, hence also $\alpha_e$.

Otherwise, let $k=|\omega\setminus W_e|$ and let $v$ be the eventual
value of $u_k[s]$. At each sufficiently late stage $s$ with
$f_e(s)=k$ we have $m=k$, so we append $D(v)v^{s+1}$. There are
infinitely many such stages. Since every cover of a right-infinite
word is a prefix, every sufficiently long cover $p$ of $\alpha_e$
would contain the first of these copies of $D(v)$. Choose a later
such stage $t$ with $(t+1)|v|\geq2|p|-1$. Then $p$ occurs in
$v^{t+1}$, contrary to~\eqref{eq:obstruction-word}. This proves
that $\alpha_e$ is multi-scale quasiperiodic iff $e\in\mathrm{COINF}$.
\end{proof}

\subsection{Infinite pictures}
A picture indexed by $\mathbb Z^2$ has no upper-left corner, so the
prefix argument of Theorem~\ref{thm:ind-sets-hard} does not apply
directly. For the multi-scale problem we use bi-infinite words,
placing a copy of the obstruction on each side of the origin.

\begin{proposition}\label{prop:index-sets-2d}
\textnormal{(1)}\ For every finite binary picture $w$, the index set
of the class $\mathrm{Cov}^2_w$ of $w$-coverable infinite pictures
is $\Pi^0_1$-complete.

\textnormal{(2)}\ The index set of the class $\mathrm{Covr}^2$ of
coverable infinite pictures is $\Sigma^0_2$-complete.

\textnormal{(3)}\ The index set of the class $\mathrm{MSCovr}^2$ of
multi-scale coverable infinite pictures is $\Pi^0_3$-complete.
\end{proposition}
\begin{proof}
The upper bounds are given in Table~\ref{tab:complexity}.

\smallskip
\textbf{(1)}\ Suppose that $w$ has dimensions $m\times n$. Choose
a letter $c$ such that $w$ is not the constant picture with entry $c$.
Let $Y$ be a $\Pi^0_1$ set and let $(U^s)_{s\in\omega}$ approximate
its complement as in Theorem~\ref{thm:ind-sets-easy}(1).
Partition $\mathbb Z^2$ into the rectangles
\[
 [im\dots(i+1)m-1]\times[jn\dots(j+1)n-1],\qquad i,j\in\mathbb Z.
\]
For the rectangle indexed by $(i,j)$ put $s=\max(|i|,|j|)$.
Fill this rectangle with $w$ if $e\notin U^s$, and with $c$ otherwise.
If $e\in Y$, the copies of $w$ cover the resulting picture.
Otherwise all cells outside a finite rectangle have entry $c$.
A cell sufficiently far from this rectangle cannot lie in any
occurrence of $w$. This gives the desired reduction.

\smallskip
\textbf{(2)}\ For a bi-infinite word $\beta_e$ put
\begin{equation}\label{equ:alpha-beta}
 \alpha_e(i,j)=\beta_e(j),\qquad i,j\in\mathbb Z.
\end{equation}
Every finite picture occurring in $\alpha_e$ has identical rows.
Such a picture covers $\alpha_e$ iff its common row covers $\beta_e$.
Indeed, one implication follows by restricting to a row. Conversely,
an occurrence of the row can be repeated at any height. In particular,
covers of unbounded length for $\beta_e$ yield covers of simultaneously
unbounded height and width for $\alpha_e$, and conversely.

To reduce $\mathrm{FIN}$, set $\beta_e[0]=0$ at the origin.
At each step keep the old word in its current positions and extend it
on both sides by the rule
\[
 \beta_e[s+1]=
 \begin{cases}
  \beta_e[s]\,\beta_e[s]\,\beta_e[s],&W_e^{s+1}=W_e^s,\\
  10^{s+1}\,\beta_e[s]\,10^{s+1},&W_e^{s+1}\ne W_e^s.
 \end{cases}
\]
Put $\beta_e=\bigcup_s\beta_e[s]$. If $W_e$ is finite, choose $s_0$
with $W_e=W_e^{s_0}$. Then $\beta_e$ consists of repetitions
of $\beta_e[s_0]$ in both directions, so this word covers $\beta_e$. If $W_e$ is infinite,
$\beta_e$ contains a $1$ and arbitrarily long blocks of zeros, so
it has no finite cover. By~\eqref{equ:alpha-beta}, $\alpha_e$ is
coverable iff $e\in\mathrm{FIN}$.

\smallskip
\textbf{(3)}\ We use $f_e$ and the list of potential covers from
Theorem~\ref{thm:ind-sets-hard}. Start with $\beta_e[0]=u_0[0]=010$
on $[-1\dots1]$ and $d[0]=0$. Put $m=\min(d[s],f_e(s))$ and set
\[
 \beta_e[s+1]=(u_m[s])^{s+1}\,D(u_m[s])\,\beta_e[s]\,
                       D(u_m[s])\,(u_m[s])^{s+1}.
\]
As before, retain levels $0,\ldots,m$, put $d[s+1]=m+1$ and set
$u_{m+1}[s+1]=\beta_e[s+1]$. Each retained word covers the new
word by the same induction as in Theorem~\ref{thm:ind-sets-hard}.
If $e\in\mathrm{COINF}$, every level eventually stabilizes and gives
a cover of $\beta_e=\bigcup_s\beta_e[s]$. Their lengths are unbounded.

Otherwise, let $k=|\omega\setminus W_e|$. Since the recurrence for
$d[s]$ is unchanged, the verification in Theorem~\ref{thm:ind-sets-hard}
gives $d[s]\geq k$ and $u_k[s]=v$ for some fixed word $v$ and all
sufficiently large $s$. At each such stage with $f_e(s)=k$ we have
$m=k$. Fix one of these stages and consider the central block
\[
 D(v)\,\beta_e[s]\,D(v).
\]
Let $L$ be its length. Suppose that $\beta_e$ has a cover $p$ of
length at least $L$. An occurrence of $p$ covering the origin must
contain at least one of the two displayed copies of $D(v)$.
Indeed, if it contained neither, it would start strictly after the
beginning of the left copy and end strictly before the end of the
right copy, giving $|p|<L$. Since $f_e(t)=k$ infinitely often, we
can choose a later such stage $t$ with $(t+1)|v|\geq2|p|-1$.
At this stage we insert the power $v^{t+1}$.
It contains $p$, contrary to~\eqref{eq:obstruction-word}.
Consequently $\beta_e$ has covers of unbounded length iff
$e\in\mathrm{COINF}$. Applying~\eqref{equ:alpha-beta} completes
the proof.
\end{proof}

Both Theorem~\ref{thm:ind-sets-hard} and
Proposition~\ref{prop:index-sets-2d}(3) use words covered by $010$
at every stage. In particular, the lower bound for multi-scale
coverability holds even for pictures with identical rows and with
the $1\times3$ picture $010$ given as a cover.

\section*{Declarations}

\subsection*{Funding}
\begin{sloppypar}
The work was funded by the Science Committee of the Ministry of Science and Higher Education of the Republic of Kazakhstan (Grant No.~AP26198617). The work was also supported by Nazarbayev University Faculty Development Competitive Research Grants 201223FD8823. Bazhenov was supported by Nanyang Technological University Start-Up Grant.
\end{sloppypar}

\subsection*{Author contributions}
All authors made substantial contributions to the design of the work. Each author drafted the work or revised it critically for important intellectual content and approved the version to be published.

\subsection*{Competing interests}
The authors declare no competing interests.

\subsection*{Data availability statement}
No data were generated or used in this study.

\subsection*{AI use}
The authors conceived the research program and outlined the proof strategies. ChatGPT-6.2 assisted in working out the technical details of the proofs, checking intermediate arguments and references, and preparing the LaTeX manuscript. ChatGPT also assisted with the reorganization and revision of the exposition. The authors take full responsibility for the final mathematical content.


\bibliographystyle{alpha}
\begingroup
\interlinepenalty=10000
\raggedbottom
\bibliography{refs}
\endgroup

\end{document}